\documentclass[reqno0,12pt]{amsart}
\usepackage{dsfont}
\usepackage{bm}
\usepackage{bbm}
\usepackage[nodate]{datetime}
\usepackage[hmargin=25mm,top=28mm,bottom=28mm,a4paper]{geometry}
\usepackage{color}
\usepackage[english]{babel}

\usepackage{subfig}
\usepackage{fancyhdr}
\usepackage{amsmath,amssymb,amsfonts,amsthm}
\usepackage{amstext}
\usepackage{amsmath}
\usepackage{amssymb}
\usepackage{enumerate}
\usepackage{amsbsy}
\usepackage{amsopn}
\usepackage{bbm,amsthm}
\usepackage{amscd}
\usepackage{amsxtra}
\usepackage{todonotes}
\usepackage{url}
\usepackage{cite}
\usepackage[linktocpage=true,colorlinks,citecolor=blue,linkcolor=blue,urlcolor=blue]{hyperref}
\usepackage{cleveref}

\newtheorem{theorem}{Theorem}[section]
\newtheorem*{theorem*}{Theorem}
\newtheorem{lemma}{Lemma}[section]

\theoremstyle{remark}

\newcommand{\CC}{\mathds{C}}

\newcommand{\RR}{\mathds{R}}

\newcommand{\ind}{\mathds{1}}

\newcommand{\EE}{\mathbb{E}}
\newcommand{\PP}{\mathbb{P}}

\DeclareMathOperator{\Arg}{Arg}
\begin{document}
\title{Random Dirichlet series in vertical lines}
\author[Aymone]{ Marco Aymone }
\address{Departamento de Matem\'atica, Universidade Federal de Minas Gerais, Av. Ant\^onio Carlos, 6627, CEP 31270-901, Belo Horizonte, MG, Brazil}
\email{aymone.marco@gmail.com}

\date{\today}

\begin{abstract}
For fixed $1/2<\sigma\leq 1$, we consider the problem of obtaining upper and lower bounds for
$$\sup_{t\in[0,T]}\left|\sum_p\frac{f(p)}{p^{\sigma+it}}\right|,$$
where $(f(p))_p$ are i.i.d. Steinhaus random variables indexed by the primes $p$. We view this as a random analogue of $\log L(s,\chi)$, where $L(s,\chi)$ is a Dirichlet $L$-function. We give an optimal description of this supremum in the case $\sigma=1$ and provide almost optimal results in the case $1/2<\sigma<1$.
\end{abstract}

\maketitle

\section{Introduction.}
A long-standing problem for the Riemann $\zeta$ function and for Dirichlet $L$-functions concerns precise estimates for the extremal values
$$\sup_{t\in[0,T]}|\zeta(\sigma+it)|,\\\sup_{t\in[0,T]}|L(\sigma+it,\chi)|,$$
where $\sigma\in[1/2,1]$ is fixed. If $\sigma>1/2$, under the assumption of the (Generalized) Riemann hypothesis, we can consider extreme values of $\log |\zeta(\sigma+it)|$ or $\log |L(\sigma+it,\chi)|$.

In the case of $\zeta$, it is believed that this quantity behaves like
\begin{equation}\label{equation conjecture zeta sigma <1}
\sup_{t\in[0,T]}\log|\zeta(\sigma+it)|\asymp \frac{(\log T)^{1-\sigma}}{(\log\log T)^\sigma},\\ 1/2<\sigma<1,
\end{equation}
and in the $\sigma=1$ case, a precise conjecture by Granville--Soundararajan states that
$$\sup_{t\in[0,T]}|\zeta(1+it)|=e^\gamma(\log\log T+\log\log\log T+C_1+o(1)),$$
for some explicit constant $C_1$; see \cite{gran_sound_extreme_1_line}.

In the case $1/2<\sigma<1$, Montgomery showed in \cite{montgomery_extreme_values} the lower bound in \eqref{equation conjecture zeta sigma <1}. For recent progress on $\Omega$ bounds, we refer to \cite{aisleitner_extreme_zeta_1} by Aistleitner--Mahatab--Munsch and the references therein, and to \cite{sourmelidis_omega_zeta} by Minelli--Sourmelidis and its historical overview in their Section 1.2. 

Regarding upper bounds, the currently known ones are, perhaps, still far from the truth, even assuming the Riemann hypothesis. Here we refer to \cite{carneiro_upper_bounds_zeta} by Carneiro--Chandee for the current best-known upper bound and its historical references.

In the case of $L$-functions, one is usually interested in the $q$-aspect: $\max_{\chi}|L(s,\chi)|$ as $\chi$ runs over the Dirichlet characters modulo $q$; see, for instance, \cite{aistleitner_q_aspect} by Aistleitner--Mahatab--Munsch--Peyrot, \cite{darbar_maiti} by Darbar--Maiti and \cite{breteche_gal_sums} by Bret\`eche--Tenenbaum.

For a fixed Dirichlet character $\chi$, the $t$-aspect of a broader class of $L$-functions, including Dirichlet $L$-functions, was studied by Aistleitner--Pa\'nkowski \cite{aistleitner_pankowski}, who established the best-known $\Omega$-bounds for $L(\sigma+it,\chi)$ as $t\to\infty$. In the strip $1/2<\sigma<1$, their lower bound falls slightly short of Montgomery's result \cite{montgomery_extreme_values} for $\zeta$ (see \eqref{equation conjecture zeta sigma <1}). Indeed, Montgomery's argument relies on a quantitative form of homogeneous Diophantine approximation combined with the positivity of the coefficients of $\zeta$, a feature that most of Dirichlet $L$-functions do not share.

In this paper, we are interested in a random analogue of $L(s,\chi)$. Here we consider the $t$-aspect of
$$F(s):=\sum_{n=1}^\infty\frac{f(n)}{n^s},$$
where $f$ is a Steinhaus random multiplicative function; that is, over the primes $p$, $(f(p))_p$ are i.i.d. with $f(p)$ having a Steinhaus distribution (the uniform distribution on the complex unit circle), and at the positive integers $n$,
$$f(n)=\prod_{p^a\| n}f(p)^a.$$ 
The series $F(s)$ converges almost surely in the half-plane $\Re(s)>1/2$ and possesses an Euler product representation there:
$$F(s)=\prod_p(1-f(p)p^{-s})^{-1}.$$
However, it cannot be analytically continued beyond the $\Re(s)=1/2$ line, nor does it have a functional equation, thus differing from the cases treated by Aistleitner--Pa\'nkowski in \cite{aistleitner_pankowski}.

By taking the logarithm of this Euler product, the extreme values of $F(s)$ are captured by the extreme values of the following sum of independent random variables
$$P(s):=\sum_p\frac{f(p)}{p^s},$$
which is the focus of this paper.

By the Kolmogorov Series Theorem and general results for Dirichlet series, $P(s)$ converges almost surely in the half-plane $\Re(s)>1/2$. The first result in the literature on upper bounds for the $t$-aspect of random Dirichlet series with independent summands dates back to Carlson \cite{carlson}, in 1933. Building on this paper, Sidoravicius and the author improved Carlson's upper bound in \cite{aymonebiased} in 2017. Carlson's paper seems to have been missed in the literature, and in 1980, Queff\'elec \cite{queffelec} proved a stronger upper bound when the series under consideration is obtained by summing over all positive integers.

Following the method introduced by Queff\'elec, we adapt and strengthen his result in the setting of sums over primes.

\begin{theorem}\label{theorema upper bound} Let $(f(p))_{p}$ be an i.i.d. sequence of Steinhaus random variables. Then, for each fixed $1/2<\sigma<1$, almost surely there is a random $T_\sigma>0$ such that 
$$\sup_{t\in[0,T]}\left|\sum_{p}\frac{f(p)}{p^{\sigma+it}}\right|\leq\frac{c_0}{(1-\sigma)\sqrt{\sigma-1/2}} \frac{(\log T)^{1-\sigma}}{(\log\log T)^{\sigma}},\\ \forall\, T\geq T_\sigma,$$
where $c_0>0$ is an absolute constant.
In the case $\sigma=1$, almost surely there is a random $T_1>0$ such that
$$\sup_{t\in[0,T]}\left|\sum_{p}\frac{f(p)}{p^{1+it}}\right|\leq \log\log\log T+O(1),\\\forall\, T\geq T_1.$$
\end{theorem}

It is interesting to observe that the result above gives, in the $1/2<\sigma<1$ case, the missing conjectured upper bound for $\zeta$ as in \eqref{equation conjecture zeta sigma <1}.

Regarding $\Omega$ bounds, we prove the following result.

\begin{theorem}\label{theorem lower bound} Let $(f(p))_{p}$ be an i.i.d. sequence of Steinhaus random variables. Then, for each fixed $1/2<\sigma<1$, almost surely, there is a random $T_0>0$ such that for all $T\geq T_0$,
$$\sup_{t\in[0,T]}\left|\sum_{p}\frac{f(p)}{p^{\sigma+it}}\right|\geq\frac{c_1}{(1-\sigma)} \frac{(\log T)^{1-\sigma}}{\log\log T},$$
where $c_1>0$ is an absolute constant.
In the case $\sigma=1$, almost surely, there is a random $T_1>0$ such that for all $T\geq T_1$,
$$\sup_{t\in[0,T]}\left|\sum_{p}\frac{f(p)}{p^{1+it}}\right|\geq \log\log\log T+O(1).$$
\end{theorem}

Thus, by Theorems \ref{theorema upper bound} and \ref{theorem lower bound}, we obtain a sharp estimate in the $\sigma=1$ case; that is, almost surely, we have, as $T\to\infty$,
$$\sup_{t\in[0,T]}\left|\sum_{p}\frac{f(p)}{p^{1+it}}\right|= \log\log\log T+O(1).$$

In the case $1/2<\sigma<1$, Theorem \ref{theorem lower bound} has the same strength as the results of Aistleitner--Pa\'nkowski \cite{aistleitner_pankowski} for $L$-functions.

\section{Preliminaries}
\subsection{Notation}
Throughout the paper, we adopt the following standard notation:
\begin{itemize}
    \item \textbf{Primes and arithmetic functions.} The letter $p$ always denotes a prime number, and sums or products indexed by $p$ (such as $\sum_p$ and $\prod_p$) run over all primes. For $y > 0$, $\pi(y) := \sum_{p \le y} 1$ denotes the prime-counting function. For $x \in \RR$, $\lfloor x \rfloor$ denotes the greatest integer less than or equal to $x$, and $\log x$ denotes the natural logarithm.

    \item \textbf{Complex variables.} A complex variable is written as $s = \sigma + it$ with $\sigma, t \in \RR$. For $z \in \CC$, $\Re z$ and $\Im z$ denote its real and imaginary parts, respectively, and $\Arg z \in (-\pi, \pi]$ denotes its principal argument (for $z \neq 0$).

    \item \textbf{Probability.} We denote by $\PP(\cdot)$ and $\EE(\cdot)$ the probability and expectation operators, respectively, and by $\ind_{\mathcal{A}}$ the indicator function of an event $\mathcal{A}$. Unless stated otherwise, $(f(p))_p$ denotes an i.i.d.\ sequence of Steinhaus random variables (uniformly distributed on the unit circle $\{z \in \CC : |z| = 1\}$), extended completely multiplicatively to all positive integers via $f(n) := \prod_{i=1}^\ell f(p_i)^{a_i}$ for $n = \prod_{i=1}^\ell p_i^{a_i}$.

    \item \textbf{Asymptotic notation.} For functions $g$ and $h$ with $h > 0$, we write $g(x) = O(h(x))$ or $g(x) \ll h(x)$ if there exists a constant $C > 0$ such that $|g(x)| \le C h(x)$ in the relevant limit (for instance, as $T \to \infty$ or $j \to \infty$). We write $g(x) = o(h(x))$ if $\lim g(x)/h(x) = 0$, $g(x) \sim h(x)$ if $\lim g(x)/h(x) = 1$, and $g(x) \asymp h(x)$ if $h(x) \ll g(x) \ll h(x)$. Finally, $g(x) = \Omega(h(x))$ means that $\limsup |g(x)|/h(x) > 0$.
\end{itemize}

\subsection{Hoeffding's inequality}
A classical inequality for real-valued independent random variables $(X_n)_n$ is the following, due to Hoeffding \cite{hoeffding}:
If $a_n\leq X_n\leq b_n$ for real numbers $a_n$ and $b_n$, then for any $\lambda>0$,
$$\PP\left(\left|\sum_{n\leq N} (X_n-\EE X_n)\right|\geq \lambda \right)\leq 2\exp\left(-\frac{2\lambda^2}{\sum_{n\leq N}(b_n-a_n)^2}\right).$$
This can be easily extended to the case $N=\infty$ if $\sum_{n=1}^\infty (b_n-a_n)^2<\infty$ by using the Kolmogorov Series Theorem.

In the case where $(X_n)_n$ are complex-valued and $|X_n|\leq a_n$ for all $n$, we can deduce the following result.

\begin{lemma}[Hoeffding's inequality for complex random variables]\label{lemma hoeffding} Let $(X_n)_n$ be independent complex random variables with $\EE X_n=0$ and $|X_n|\leq a_n$ for all $n$, where $\sum_{n=1}^\infty a_n^2<\infty$. Then, for any $\lambda>0$,
$$\PP\left(\left|\sum_{n=1}^\infty X_n\right|\geq \lambda \right)\leq 4\exp\left(-\frac{\lambda^2}{4\sum_{n=1}^\infty a_n^2}\right).$$
\end{lemma}
\begin{proof}
By splitting each $X_n$ into its real and imaginary parts, and by the pigeonhole principle, we obtain that
$$\PP\left(\left|\sum_{n=1}^\infty X_n\right|\geq \lambda \right)\leq\PP\left(\left|\sum_{n=1}^\infty \Re X_n\right|\geq \lambda/\sqrt{2} \right)+\PP\left(\left|\sum_{n=1}^\infty \Im X_n\right|\geq \lambda/\sqrt{2} \right).$$
Now $-a_n\leq \Re X_n\leq a_n$ and $-a_n\leq \Im X_n\leq a_n$, and hence the classical Hoeffding inequality is applicable to the real and imaginary parts separately:
\begin{align*}
    &\PP\left(\left|\sum_{n=1}^\infty \Re X_n\right|\geq \lambda/\sqrt{2} \right)\leq 2\exp\left(-\frac{2(\lambda/\sqrt{2})^2}{4\sum_{n=1}^{\infty}a_n^2}\right),\\
   & \PP\left(\left|\sum_{n=1}^\infty \Im X_n\right|\geq \lambda/\sqrt{2} \right)\leq 2\exp\left(-\frac{2(\lambda/\sqrt{2})^2}{4\sum_{n=1}^{\infty}a_n^2}\right),
\end{align*}
from which the result follows.
\end{proof}
\section{Proof of the main results}

\subsection{Proof of the upper bound -- Theorem \ref{theorema upper bound}}

As mentioned in the introduction, we now prove Theorem \ref{theorema upper bound} by employing the method introduced by Queff\'elec in \cite{queffelec}.

\begin{proof}
Let $\sigma\in(1/2,1]$ be fixed. For non-negative integers $j$ and $r$, we let $n_j:=e^{j}$ and $m_{j,r}:=n_je^{r/(\sigma-1/2)}$, and decompose the sum
$$\sum_{p}\frac{f(p)}{p^{\sigma+it}}=\sum_{p\leq n_j}\frac{f(p)}{p^{\sigma+it}}+\sum_{r=0}^\infty \sum_{m_{j,r}<p\leq m_{j,r+1}}\frac{f(p)}{p^{\sigma+it}}.$$

To simplify notation, we let
$$P_{j,r}(\sigma+it):=\sum_{m_{j,r}<p\leq m_{j,r+1}}\frac{f(p)}{p^{\sigma+it}}.$$

Let $N$ be the number of equally spaced points $\{t_k=kT/N\}_{0\leq k\leq N}$ in the interval $[0,T]$. Observe that for each $t\in(t_k,t_{k+1}]$, by the Mean Value Theorem, 
$$|P_{j,r}(\sigma+it)-P_{j,r}(\sigma+it_k)|\leq \frac{T}{N}\max_{t\in[t_k,t_{k+1}]}|P_{j,r}'(\sigma+it)|,$$
and hence
$$\sup_{t\in[0,T]}\left|P_{j,r}(\sigma+it)\right|\leq \max_{k\leq N}\left|P_{j,r}(\sigma+it_k)\right|+\frac{T}{N}\sup_{t\in[0,T]}\left|\sum_{m_{j,r}<p\leq m_{j,r+1}}\frac{f(p)\log p}{p^{\sigma+it}}\right|.$$
For the derivative, we use Mertens' estimate and bound
$$\left|\sum_{m_{j,r}<p\leq m_{j,r+1}}\frac{f(p)\log p}{p^{\sigma+it}}\right|\leq m_{j,r+1}^{1-\sigma}\sum_{m_{j,r}<p\leq m_{j,r+1}}\frac{\log p}{p}\ll m_{j,r+1}^{1-\sigma}\log m_{j,r+1}.$$
Select $N:=N(j,r)=\lfloor Tm_{j,r+1}^{2-\sigma}\rfloor +1$, so that
$$\sup_{t\in[0,T]}\left|P_{j,r}(\sigma+it)\right|\leq \max_{k\leq N}\left|P_{j,r}(\sigma+it_k)\right|+O\left(\frac{\log m_{j,r}}{m_{j,r}}\right).$$

Before we proceed, observe that, by Riemann--Stieltjes integration and the Prime Number Theorem,
$$\EE |P_{j,r}(\sigma+it)|^2=\sum_{m_{j,r}< p \leq m_{j,r+1}}\frac{1}{p^{2\sigma}}\ll \frac{1}{(\sigma-1/2)m_{j,r}^{2\sigma-1}\log m_{j,r}}.$$

In what follows, 
$$\lambda_{j,r}:=\frac{6}{\sqrt{\sigma-1/2}}\frac{\sqrt{\log (Tm_{j,r})}}{m_{j,r}^{\sigma-1/2}\sqrt{\log m_{j,r}}},$$
and hence it is much larger than $O\left(\frac{\log m_{j,r}}{m_{j,r}}\right)$ for sufficiently large $j$. Therefore, by the rotation invariance of Steinhaus random variables, the union bound, and Hoeffding's inequality (\Cref{lemma hoeffding}), we have that
\begin{align*}
\PP\left(\sup_{ t \in[0,T]}|P_{j,r}(\sigma+it)|\geq \lambda_{j,r} \right) &\leq 4 N\PP\left(|P_{j,r}(\sigma)|\geq (1+o(1))\lambda_{j,r}\right)\\
&\leq 4N \exp\left(-\frac{(1+o(1))\lambda_{j,r}^2(\sigma-1/2)m_{j,r}^{2\sigma-1}\log m_{j,r}}{4}\right).
\end{align*}
Therefore, for sufficiently large $T$ and $j$, we have that
$$\PP\left(\sup_{t\in[0,T]}|P_{j,r}(\sigma+it)|\geq \lambda_{j,r} \right)\ll\frac{1}{T^2m_{j,r}^2}.$$
Now choose $T=T_j$, where the relation between $T_j$ and $n_j$ will be clear shortly. Hence,
$$\PP\left(\sup_{t\in[0,T_j]}|P_{j,r}(\sigma+it)|\geq \frac{6}{\sqrt{\sigma-1/2}}\cdot\frac{\sqrt{\log (T_j m_{j,r})}}{m_{j,r}^{\sigma-1/2}\sqrt{\log m_{j,r}}} \right)\ll \frac{1}{ e^{j}e^{r/(\sigma-1/2)}}.$$
Since the sum in $j$ and $r$ is absolutely convergent, by the Borel--Cantelli Lemma, with probability $1$, there exists a (random) $j_0$ such that for all $j\geq j_0$ and all $r\geq 0$, we have that
$$\sup_{t\in[0,T_j]}|P_{j,r}(\sigma+it)|\leq \frac{6}{\sqrt{\sigma-1/2}}\cdot\frac{\sqrt{\log (T_j m_{j,r})}}{m_{j,r}^{\sigma-1/2}\sqrt{\log m_{j,r}}}.$$

Therefore, in this event of probability $1$, for $j\geq j_0$, 
$$\sup_{t\in[0,T_j]}\left|\sum_{p}\frac{f(p)}{p^{\sigma+it}}\right|\leq \sum_{p\leq n_j}\frac{1}{p^\sigma}+\sum_{r=0}^\infty\sup_{t\in[0,T_j]}|P_{j,r}(\sigma+it)|.$$
For the sum in $r$, we have that
\begin{align*}
\sum_{r=0}^\infty\sup_{t\in[0,T_j]}|P_{j,r}(\sigma+it)|&\ll \frac{1}{\sqrt{\sigma-1/2}} \sum_{r=0}^\infty\frac{\sqrt{\log (T_j m_{j,r})}}{m_{j,r}^{\sigma-1/2}\sqrt{\log m_{j,r}}}\\
&\ll \frac{1}{\sqrt{\sigma-1/2}}\left( \frac{\sqrt{\log T_j}}{n_j^{\sigma-1/2}\sqrt{\log n_j}}\sum_{r=0}^\infty e^{-r}+\frac{1}{n_{j}^{\sigma-1/2}}\sum_{r=0}^\infty e^{-r}\right)\\
&\ll \frac{1}{\sqrt{\sigma-1/2}}\cdot \frac{\sqrt{\log T_j}}{n_j^{\sigma-1/2}\sqrt{\log n_j}},
\end{align*}
where above we used the subadditivity of $x\mapsto\sqrt{x}$ for $x\geq 1$.

In the case $1/2<\sigma<1$, the first sum is bounded by
$$\sum_{p\leq n_j}\frac{1}{p^\sigma}\ll \frac{1}{1-\sigma}\cdot\frac{n_j^{1-\sigma}}{\log n_j},$$
and in the case $\sigma=1$, we have, by Mertens' estimate,
$$\sum_{p\leq n_j}\frac{1}{p}= \log\log n_j+O(1).$$

Consequently, in the case $1/2<\sigma<1$,
$$\sup_{t\in[0,T_j]}\left|\sum_{p}\frac{f(p)}{p^{\sigma+it}}\right|\ll \frac{1}{1-\sigma}\cdot\frac{n_j^{1-\sigma}}{\log n_j}+\frac{1}{\sqrt{\sigma-1/2}}\cdot \frac{\sqrt{\log T_j}}{n_j^{\sigma-1/2}\sqrt{\log n_j}},$$
and in the case $\sigma=1$,
$$\sup_{t\in[0,T_j]}\left|\sum_{p}\frac{f(p)}{p^{1+it}}\right|\leq \log\log n_j+O(1)+c\frac{\sqrt{\log T_j}}{\sqrt{n_j\log n_j}},$$
for some large constant $c>0$.

We recall that, up to now, $T_j$ can be any sequence, and so, in the case $1/2<\sigma<1$, we make the optimal choice $T_j$ such that
$$n_j=(\log T_j)(\log\log T_j),$$
and for $\sigma=1$,
$$n_j\log n_j=\log T_j.$$

Then, for sufficiently large $j$, in the case $1/2<\sigma<1$,
$$\sup_{t\in[0,T_j]}\left|\sum_{p}\frac{f(p)}{p^{\sigma+it}}\right|\ll \frac{1}{(1-\sigma)\sqrt{\sigma-1/2}}\frac{(\log T_j)^{1-\sigma}}{(\log \log T_j)^{\sigma}},$$
and in the case $\sigma=1$,
$$\sup_{t\in[0,T_j]}\left|\sum_{p}\frac{f(p)}{p^{1+it}}\right|\leq \log\log\log T_j+O(1).$$

For arbitrary, sufficiently large $T$, select $j$ such that $T_{j-1}<T\leq T_j$, and observe that $\log T$ has size proportional to $\log T_{j}$; hence, the theorem follows.
\end{proof}

\subsection{Proof of the lower bound -- Theorem \ref{theorem lower bound}} 
We now prove Theorem \ref{theorem lower bound} by employing an argument communicated to us by Youness Lamzouri.

\begin{proof} Let $\bm{x}:=(x_p)_{p\leq y}$ be any realization of the Steinhaus random variables $(f(p))_{p\leq y}$, where $y$ is a parameter depending on $T$, to be chosen shortly. Let $1/2<\sigma\leq 1$ be fixed. In the case $1/2<\sigma<1$, we will show that
$$\sup_{t\in[0,T]}\left|\sum_{p\leq y}\frac{x_p}{p^{\sigma+it}}\right|\geq c_1\frac{(\log T)^{1-\sigma}}{\log\log T},$$
for some constant $c_1$ depending on $\sigma$. In the case $\sigma=1$, we will show that
$$\sup_{t\in[0,T]}\left|\sum_{p\leq y}\frac{x_p}{p^{1+it}}\right|\geq \log\log\log T+O(1).$$
Our approach is based on the high moments
$$M_{y,k}(\bm{x},T):=\frac{1}{T}\int_{0}^T\left|\sum_{p\leq y}\frac{x_p}{p^{\sigma+it}}\right|^{2k}dt,$$
where $k$ is a positive integer depending on $T$.

We extend the sequence by setting $x_n=x_{p_1}^{a_1}\cdot...\cdot x_{p_\ell}^{a_\ell}$ if $n=p_1^{a_1}\cdot...\cdot p_\ell^{a_\ell}$. Then we can write
\begin{align*}
\left(\sum_{p\leq y}\frac{x_p}{p^{\sigma+it}}\right)^{k}&=\sum_{p_1,..,p_k\leq y}\frac{x_{p_1}\cdot...\cdot x_{p_k}}{(p_1\cdot...\cdot p_k)^{\sigma+it}}\\
&=\sum_{n\leq y^k}\frac{x_n}{n^{\sigma+it}}\sum_{\substack{p_1,...,p_k\leq y\\ p_1\cdot...\cdot p_k=n}}1\\
&=\sum_{n\leq y^k}\frac{x_n}{n^{\sigma+it}}\tau_{k,y}(n),
\end{align*}
where
$$\tau_{k,y}(n):=\sum_{\substack{p_1,...,p_k\leq y\\ p_1\cdot...\cdot p_k=n}}1$$
is the number of representations of $n$ as $n=p_1\cdot...\cdot p_k$ with $p_j\leq y$.

Therefore,
\begin{align*}
M_{y,k}(\bm{x},T)&=\frac{1}{T}\int_{0}^T\left|\sum_{n\leq y^k}\frac{x_n}{n^{\sigma+it}}\tau_{k,y}(n)\right|^{2}dt\\
&=\sum_{n\leq y^k}\frac{\tau_{k,y}(n)^2}{n^{2\sigma}}+\frac{1}{T}\sum_{\substack{n,m\leq y^k\\n\neq m}}\frac{x_nx_m\tau_{k,y}(n)\tau_{k,y}(m)}{(nm)^\sigma}\int_{0}^T(n/m)^{it}dt\\
&=\sum_{n\leq y^k}\frac{\tau_{k,y}(n)^2}{n^{2\sigma}}+O\left(\frac{1}{T}\sum_{\substack{n,m\leq y^k\\n\neq m}}\frac{\tau_{k,y}(n)\tau_{k,y}(m)}{(nm)^\sigma|\log(n/m)|}\right),\\
\end{align*}
since $|x_n|\leq 1$. Now $|\log(n/m)|^{-1}$ attains its largest value when $n/m$ is close to $1$. Since $n\neq m$, this largest value has size proportional to $\max\{n,m\}$. Since $n,m\leq y^k$, we choose $y$ and $k$ such that $y^{k}\leq T^{1/3}$.
Therefore,
\begin{align*}
\frac{1}{T}\sum_{\substack{n,m\leq y^k\\n\neq m}}\frac{\tau_{k,y}(n)\tau_{k,y}(m)}{(nm)^\sigma|\log(n/m)|}&\ll \frac{1}{T^{2/3}}\sum_{\substack{n,m\leq y^k\\n\neq m}}\frac{\tau_{k,y}(n)\tau_{k,y}(m)}{(nm)^\sigma}\\
&\ll \frac{1}{T^{2/3}}\left(\sum_{n\leq y^k}\frac{\tau_{k,y}(n)}{n^\sigma}\right)^2\\
&=\frac{1}{T^{2/3}}\left(\sum_{p\leq y}\frac{1}{p^\sigma}\right)^{2k}\\
&\leq\frac{1}{T^{2/3}}\left(\sum_{p\leq y}\frac{1}{\sqrt{p}}\right)^{2k}\\
&\ll \frac{1}{T^{1/3}}.
\end{align*}

Now observe that the main term $\sum_{n\leq y^k}\frac{\tau_{k,y}(n)^2}{n^{2\sigma}}$ is exactly equal to 
$$\EE\left(\left|\sum_{p\leq y}\frac{f(p)}{p^\sigma}\right|^{2k}\right).$$
We will now lower bound this expectation. To this end, let $\mathcal{A}$ be the event in which $\Arg  f(p)\in[-\pi/3,\pi/3]$ for each $p\leq y$, in the case $1/2<\sigma<1$, and let $\mathcal{A}$ be the event in which $\Arg  f(p)\in[-\pi/\log\log T,\pi/\log\log T]$ for each $p\leq y$, in the $\sigma=1$ case. If $1/2<\sigma<1$, on $\mathcal{A}$, we have that
$$\left|\sum_{p\leq y}\frac{f(p)}{p^\sigma}\right|\geq \sum_{p\leq y}\frac{\Re f(p)}{p^\sigma}\geq \frac{1}{2}\sum_{p\leq y}\frac{1}{p^\sigma}\sim\frac{y^{1-\sigma}}{2(1-\sigma)\log y}.$$

In the case $\sigma=1$, on $\mathcal{A}$, we have that
$$\left|\sum_{p\leq y}\frac{f(p)}{p^\sigma}\right|\geq  \left(1+O\left(\frac{1}{(\log\log T)^2}\right)\right)\log\log y.$$

Thus, if $1/2<\sigma<1$, we obtain that
$$\EE\left(\left|\sum_{p\leq y}\frac{f(p)}{p^\sigma}\right|^{2k}\right)\geq\EE\left(\ind_{\mathcal{A}}\left|\sum_{p\leq y}\frac{f(p)}{p^\sigma}\right|^{2k}\right)\geq \left(\frac{y^{1-\sigma}}{3(1-\sigma)\log y}\right)^{2k}3^{-\pi(y)},$$

and in the case $\sigma=1$,
$$\EE\left(\left|\sum_{p\leq y}\frac{f(p)}{p}\right|^{2k}\right)\geq \left( \left(1+O\left(\frac{1}{(\log\log T)^2}\right)\right)  \log\log y \right)^{2k}(\log\log T)^{-\pi(y)}.$$

Combining these estimates, in the $1/2<\sigma<1$ case, we have that
$$\sup_{t\in[0,T]}\left|\sum_{p\leq y}\frac{x_p}{p^{\sigma+it}}\right|\geq M_{y,k}(\bm{x},T)^{1/(2k)}\geq \frac{y^{1-\sigma}}{3(1-\sigma)\log y}3^{-\pi(y)/k}+O(T^{-1/(6k)}),$$
and in the $\sigma=1$ case,
$$\sup_{t\in[0,T]}\left|\sum_{p\leq y}\frac{x_p}{p^{1+it}}\right|\geq \left(\left(1+O\left(\frac{1}{(\log\log T)^2}\right)\right)\log\log y\right)(\log\log T)^{-\pi(y)/k}+O(T^{-1/(6k)}).$$

Now we turn to the choice of $k$ and $y$. The only restriction we encountered was that $y^k\leq T^{1/3}$. We choose $k=\lfloor (\log T)/(3\log\log T)\rfloor $, and $y=\log T$ in the case $1/2<\sigma<1 $, and $y=\frac{\log T}{(\log\log T)^2}$ in the $\sigma=1$ case. 

In each case, we have that
$$\sup_{t\in[0,T]}\left|\sum_{p\leq y}\frac{x_p}{p^{\sigma+it}}\right|\geq \frac{1}{80(1-\sigma)}\frac{(\log T)^{1-\sigma}}{\log\log T},\,1/2<\sigma<1,$$
$$\sup_{t\in[0,T]}\left|\sum_{p\leq y}\frac{x_p}{p^{1+it}}\right|\geq \log\log\log T+O(1),\,\sigma=1.$$

Now let $\bm{t}$ be the random number in the interval $[0,T]$ such that
$$\sup_{t\in[0,T]}\left|\sum_{p\leq y}\frac{f(p)}{p^{\sigma+it}}\right|=\left|\sum_{p\leq y}\frac{f(p)}{p^{\sigma+i\bm{t}}}\right|.$$

Observe that $\bm{t}$ is independent of $(f(p))_{p>y}$, and $(f(p)p^{-i\bm{t}})_{p>y}$ has the same conditional distribution as $(f(p))_{p>y}$. Therefore, on the event $\mathcal{B}_T$ in which
$$\left|\sum_{p> y}\frac{f(p)}{p^{\sigma+i\bm{t}}}\right|\leq \frac{1}{100(1-\sigma)}\frac{(\log T)^{1-\sigma}}{\log\log T},\,1/2<\sigma<1,$$
or
$$\left|\sum_{p> y}\frac{f(p)}{p^{1+i\bm{t}}}\right|\leq 10,\,\sigma=1,$$
we obtain that
$$\sup_{t\in[0,T]}\left|\sum_{p}\frac{f(p)}{p^{\sigma+it}}\right|\geq \frac{1}{400(1-\sigma)}\frac{(\log T)^{1-\sigma}}{\log\log T},\,1/2<\sigma<1,$$
$$\sup_{t\in[0,T]}\left|\sum_{p}\frac{f(p)}{p^{1+it}}\right|\geq \log\log\log T+O(1),\,\sigma=1.$$

Now, in the case $1/2<\sigma<1$, by Lemma \ref{lemma hoeffding}, conditioned on $\bm{t}$, $\mathcal{B}_T^c$ has probability at most
\begin{align*}
\PP(\mathcal{B}_T^c|\bm{t})&\leq4\exp\left(-\frac{1}{4\cdot100^2(1-\sigma)^2}\frac{(\log T)^{2(1-\sigma)}}{(\log\log T)^2}\frac{1}{\sum_{p>y}\frac{1}{p^{2\sigma}}}  \right)\\
&\leq 4\exp\left(-\frac{1}{4\cdot100^2(1-\sigma)^2}\frac{(\log T)^{2(1-\sigma)}}{(\log\log T)^2}\frac{1}{\sum_{p}\frac{1}{p^{2\sigma}}}\right).
\end{align*}
Since $\PP(\mathcal{B}_T^c)=\EE( \PP(\mathcal{B}_T^c|\bm{t}))$, the same inequality holds for $\PP(\mathcal{B}_T^c)$.  Therefore, by the Borel--Cantelli Lemma, for $T_k=e^k$, $\sum_{k=1}^\infty \PP(\mathcal{B}_{T_k}^c)<\infty$, meaning that, almost surely, for all $k\geq k_0$, for some random $k_0$, we have that
$$\sup_{t\in[0,T_k]}\left|\sum_{p}\frac{f(p)}{p^{\sigma+it}}\right|\geq \frac{1}{400(1-\sigma)}\frac{(\log T_k)^{1-\sigma}}{\log\log T_k}.$$
Since $\log T_k\sim \log T_{k+1}$ as $k\to\infty$, we get that, almost surely, the last estimate above holds for all $T\geq T_0$ for some random $T_0$.

In the $\sigma=1$ case, conditioned on $\bm{t} $, for sufficiently large $T>0$, we have that $\mathcal{B}_T^c$ has probability at most
\begin{align*}
\PP(\mathcal{B}_T^c|\bm{t})\leq 4\exp\left(-25\frac{1}{\sum_{p>y}\frac{1}{p^{2}}}  \right)\leq 4\exp\left(-20\frac{\log T}{\log\log  T}\right).
\end{align*}
Again $\PP(\mathcal{B}_T^c)=\EE( \PP(\mathcal{B}_T^c|\bm{t}))$, and by selecting $T_k=e^k$ as before, we obtain that $\sum_{k=1}^\infty \PP(\mathcal{B}_{T_k}^c)$ converges, and hence that, almost surely, there is a random $T_1>0$ such that for all $T\geq T_1$,
$$\sup_{t\in[0,T]}\left|\sum_{p}\frac{f(p)}{p^{1+it}}\right|\geq \log\log\log T+O(1).$$
This completes the proof.
\end{proof}

\noindent\textbf{AI assistance.} The underlying ideas are due to the author and his colleagues. Google Gemini 4 Hydrogen was used to review the mathematical arguments, check spelling and grammar, and sharpen the dependence on $\sigma$ in the inequalities of Theorem \ref{theorema upper bound}. The paper's presentation is due to the author as well as the responsibility for its mathematical content.

\noindent\textbf{Acknowledgements.} The author would like to thank Rodrigo Angelo and Alexandre de Faveri for fruitful discussions on the subject of this paper, and the CRM-Montreal for its hospitality during the thematic program \textit{Probability in Number Theory}. Special thanks are due to Youness Lamzouri for stimulating discussions during the program and for communicating the ideas and steps that led to the lower bound in Theorem \ref{theorem lower bound}.



\bibliographystyle{plain}
\bibliography{ay.bib}

\end{document}